\documentclass[a4paper,11pt]{article}
\usepackage[margin=27mm]{geometry}
\usepackage{fontspec}
\usepackage{amsmath,amssymb,amsthm,mathtools}
\usepackage{indentfirst}
\usepackage{tikz}
\usepackage[hidelinks]{hyperref}
\usepackage{verbatim}
\usepackage{authblk}
\hypersetup{pdftitle={Geometric medians of the Sierpinski gasket},pdfauthor={}}
\newtheorem{theorem}{Theorem}[section]
\newtheorem{lemma}[theorem]{Lemma}
\newtheorem{proposition}[theorem]{Proposition}
\theoremstyle{definition}

\newcommand{\E}{\mathbb E}
\newcommand{\PP}{\mathbb P}
\newcommand{\R}{\mathbb R}
\newcommand{\one}{\mathbf 1}
\newcommand{\M}{\mathcal M}
\newcommand{\Sset}{\mathcal S}
\allowdisplaybreaks[2]

\begin{document}
\begin{sloppypar}
\title{Geometric medians of the Sierpiński gasket}
		\author[a]{Xiaohan Li \thanks{18377147@buaa.edu.cn}}
        \author[a]{Qingcheng Zeng
        \thanks{qczeng@buaa.edu.cn}}
        \author[b]{Cheng Zeng
        \thanks{czeng@sdtbu.edu.cn}}
        \author[a]{Yumei Xue \thanks{yxue@buaa.edu.cn(Corresponding author)}}
		\affil[a]{{\small{School of Mathematical Sciences, Beihang University, Beijing, 100083, P. R. China}}}
        \affil[b]{{\small{School of Mathematics and Information Science, Shandong Technology and Business University, Yantai, Shandong Province, 264003, P. R. China}}}
		\date{\today}

\maketitle

\begin{abstract}
In this paper, we determine all the medians of the Sierpiński gasket. We prove that the median set of Sierpinski gasket consists of the three vertices and the three side midpoints of the central triangular hole. Furthermore, the minimum average geodesic distance of the vertices from the median set is $7/15$.

\end{abstract}


\section{Introduction}

The Sierpiński gasket is a classical fractal, with many of its topological properties have been investigated. In particular, the geodesic distance plays an important role in describing its intrinsic geometry. A natural problem is to determine the points that minimize the average geodesic distance to the whole gasket. Such points are called geometric medians \cite{Yang2010}.

Among the previous work, Davis et al. have studied the geodesics of the Sierpiński gasket and relate barycentric coordinates to distance \cite{Davis2021}. Distance sums at junction vertices of finite Sierpiński triangle graphs were computed in \cite[Proposition~2]{HinzHeideZemljic2022} and \cite[Theorem~11.4.1]{Koley2023}. These results provide a theoretical foundation for the median problem. More recently, Balakrishnan et al.  determined that the median of Sierpiński gasket consists of exactly six points: the vertices and the side midpoints of the central triangular hole \cite{Balakrishnan2026}. However, their proof is based on a conjecture on the median set of Sierpiński graphs that has not yet been fully verified. Hence, their conclusion is conditional on this conjecture and is not rigorously established. Specifically, their proof fails to exclude additional minimizers around the central triangular hole, including points that do not belong to any finite vertex set. Our work is therefore to fill this gap and give a rigorous proof.

In this paper, we first provide several properties of the geodesic distance on the Sierpiński gasket. Based on these properties, we derive an exact self-similar identity for the average geodesic distance by introducing a one-variable function which records the distance correction arising from two competing routes between cells. We then construct a comparison function on the barycentric simplex and prove a recursive inequality with a precise equality condition. This inequality gives the minimum value of the average geodesic distance. Finally, an estimate on the largest barycentric coordinate of a median is used to determine all points attaining the minimum.

\section{Preliminaries} \label{sec:definitions}

Let $q_0,q_1,q_2\in\mathbb R^2$ be the vertices of an equilateral triangle of side length one, and let $\Delta=\operatorname{conv}\{q_0,q_1,q_2\}$. For $x\in\Delta$, we use $(x_0,x_1,x_2)$ to denote its \textit{barycentric coordinates}, that is,
\[
x=\sum_{i=0}^2x_iq_i,\qquad
x_i\geq0,\qquad \sum_{i=0}^2x_i=1.
\]
Each point of $\Delta$ can be identified with its barycentric coordinates.

Let $I=\{0,1,2\}$ and define the contractive similarities by
\[
 T_i(x)=\frac{x+q_i}{2}\quad(i\in I),\qquad
 T_w=T_{w_1}\circ\cdots\circ T_{w_n}\quad(w\in I^n).
\]
Then the Sierpiński gasket $K$ is the unique nonempty compact set satisfying
\[
K=\bigcup_{i\in I}T_i(K).
\]
For a word $w$, its length is denoted by $|w|$. The empty word has length zero and $T_{\varnothing}$ is the identity. For a finite word $w$, the set $K_w=T_wK$ is a \emph{cell of level
$|w|$}, with corners $T_wq_0,T_wq_1,T_wq_2$.
Define
\[
 \pi(\omega)=\sum_{n=1}^{\infty}2^{-n}q_{\omega_n}
 \quad(\omega\in I^{\mathbb N}),
\]
then an infinite word
$\omega$ satisfying $\pi(\omega)=x$ is an \emph{address} of $x$. Indeed, the Sierpiński gasket $K$ can be written as
\[
K=\pi(I^{\mathbb N}).
\]
and the barycentric coordinates $x_i$ of $x\in K$ can be written as \[
    x_i=\sum_{n=1}^{\infty} 2^{-n}\mathbf{1}_{\{\omega_n = i\}},
\]
where \(\one_A\) is the indicator function of a set \(A\).

For a continuous curve $\gamma:[0,1]\to K$, let
\[
\ell(\gamma)=
\sup_{0=t_0<\cdots<t_m=1}
\sum_{r=1}^m|\gamma(t_r)-\gamma(t_{r-1})|
\]
be its Euclidean length. The geodesic distance on $K$, which coincides with the intrinsic distance in this case \cite{Hino2013}, is defined by
\begin{equation}\label{eq:metric}
d(x,y)=\inf\left\{
\ell(\gamma):
\gamma\in C([0,1],K),\
\gamma(0)=x,\ \gamma(1)=y
\right\}.
\end{equation}

Let $\mu$ be the natural self-similar measure on $K$ satisfying
\begin{equation}\label{eq:measure}
\mu=\frac13\sum_{i\in I}\mu\circ T_i^{-1}.
\end{equation}
Thus, for every bounded Borel function $f:K\to\mathbb R$, we have
\begin{equation}
\int_K f(y)\,d\mu(y)
=\frac13\sum_{i\in I}\int_K f(T_i u)\,d\mu(u).
\end{equation}
The \textit{average geodesic distance of vertex} $x\in K$ $F(x)$ and the \textit{geometric median set} $\M$ can be written as
\begin{equation}\label{eq:Fdef}
F(x)=\int_K d(x,y)\,d\mu(y),\qquad
\M=\operatorname*{argmin}_{x\in K}F(x)
=\{x\in K:F(x)=\inf_{z\in K}F(z)\}.
\end{equation}
$F$ is well-defined, finite and continuous. 
So $\M$ is nonempty and compact.

For distinct $i,j,k\in I$, i.e. $\{i,j,k\}=I$, let
\[
p_{ij}=\frac{q_i+q_j}{2},\qquad
 s_i=T_ip_{jk}=\frac12q_i+\frac14q_j+\frac14q_k,
 \qquad
 \Sset=\{p_{01},p_{02},p_{12},s_0,s_1,s_2\}.
\]
The six points $p_{ij}$ and $s_{i}$ are the vertices and the side midpoints of the central triangular hole of $K$.

The main result of our paper is as follows. It determines the minimum average geodesic distance of vertices and the median set.
\begin{theorem}\label{thm:main}
For the Sierpiński gasket $K$ with the geodesic distance $d$ and the self-similar measure $\mu$ defined above, we have
\begin{equation}\label{eq:main}
\min_{x\in K}F(x)=\frac7{15},
\qquad
\M=\Sset.
\end{equation}
In particular, the median set consists of the distinct permutations of the barycentric triples $(1/2,1/2,0)$ and $(1/2,1/4,1/4)$.
\end{theorem}

If the outer triangle has side length $a>0$, the corresponding similarity multiplies the geodesic distance by $a$ and maps $\mu$ to the natural self-similar measure on the scaled gasket. The minimum average geodesic distance therefore becomes $7a/15$, and the median set is the image of $\Sset$ under this similarity.


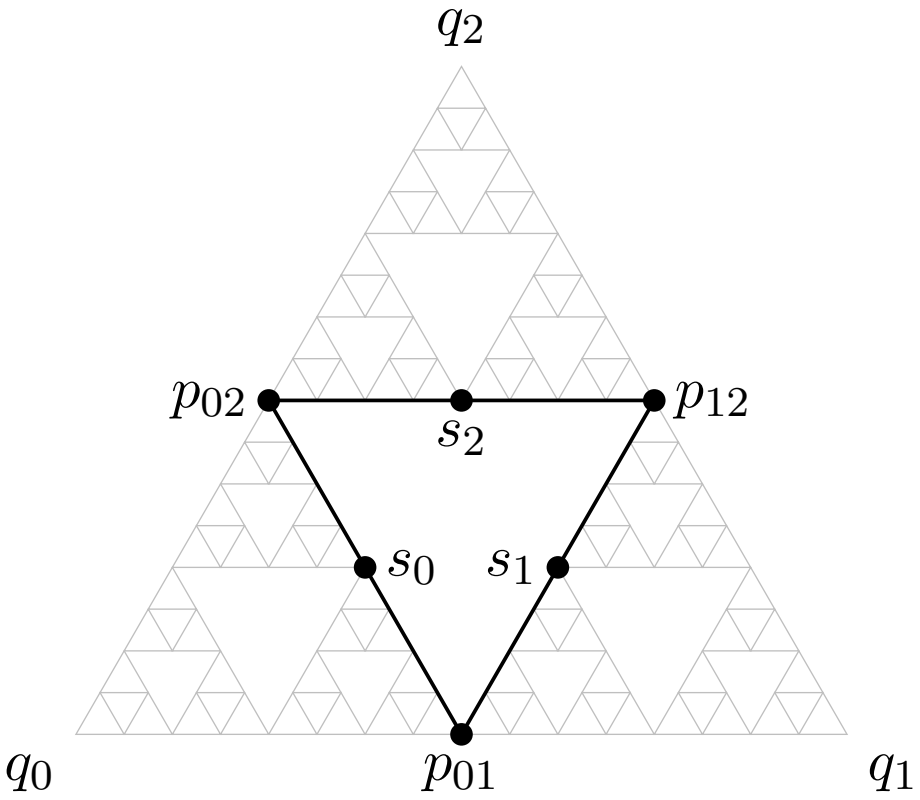
\begin{figure}[ht]
\centering
\begin{tikzpicture}[scale=.85]
\coordinate (A) at (0,0);
\coordinate (B) at (6,0);
\coordinate (C) at (3,5.1961524);
\foreach \a in {0,1,2}{\foreach \b in {0,1,2}{\foreach \c in {0,1,2}{\foreach \d in {0,1,2}{
\pgfmathsetmacro{\xx}{(\a==1 ? 3 : (\a==2 ? 1.5 : 0))+(\b==1 ? 1.5 : (\b==2 ? .75 : 0))+(\c==1 ? .75 : (\c==2 ? .375 : 0))+(\d==1 ? .375 : (\d==2 ? .1875 : 0))}
\pgfmathsetmacro{\yy}{(\a==2 ? 2.5980762 : 0)+(\b==2 ? 1.2990381 : 0)+(\c==2 ? .64951905 : 0)+(\d==2 ? .324759525 : 0)}
\draw[gray!50,line width=.25pt] (\xx,\yy)--++(.375,0)--++(-.1875,.324759525)--cycle;
}}}}
\draw[black,line width=.7pt] (3,0)--(1.5,2.5980762)--(4.5,2.5980762)--cycle;
\foreach \p in {(3,0),(1.5,2.5980762),(4.5,2.5980762),(2.25,1.2990381),(3.75,1.2990381),(3,2.5980762)}{\fill[black] \p circle (2.5pt);}
\node[below left] at (A) {$q_0$};
\node[below right] at (B) {$q_1$};
\node[above] at (C) {$q_2$};
\node[below] at (3,0) {$p_{01}$};
\node[left] at (1.5,2.5980762) {$p_{02}$};
\node[right] at (4.5,2.5980762) {$p_{12}$};
\node[right] at (2.25,1.2990381) {$s_0$};
\node[left] at (3.75,1.2990381) {$s_1$};
\node[below] at (3,2.5980762) {$s_2$};
\end{tikzpicture}
\caption{Level-four cells and the six medians.}
\label{fig:medians}
\end{figure}

\section{Paths and distances on Sierpiński gasket}\label{sec:metric}
Some geodesic properties of Sierpiński gasket on distance formula between particular vertices and alternatives for paths between cells are established in \cite{Davis2021}. This work inspires us to derive the following proofs under our settings. 

For \(n\ge0\), set
\[
 V_n=\bigcup_{|w|=n}T_w\{q_0,q_1,q_2\}.
\]
Let \(\Gamma_n\) be the \(n\)-th Sierpiński gasket obtained by joining each pair of distinct corners of every level-\(n\) cell, with all edges assigned length \(2^{-n}\). Its geodesic distance is the minimum sum of edge lengths over paths between the specified vertices.

It is notable that every edge is a line segment in \(K\). Also, any two distinct cells of the same level are either disjoint or meet at a single common corner. Indeed, \(T_i\Delta\cap T_j\Delta=\{p_{ij}\}\) for \(i\ne j\); for longer words, we can apply this observation at their first distinct
symbols. 
For \(|w|=n\), it follows that
\[
 V_n\cap K_w=T_w\{q_0,q_1,q_2\},
\]
and that the sets \(K_w\setminus V_n\) form a finite
partition of \(K\setminus V_n\) into relatively open and relatively
closed sets.

\cite{Davis2021} provides the geodesic distance between a corner of a cell and any point inside the cell:
\begin{proposition}[{Proposition~2.4 of \cite{Davis2021}}]\label{2.4}
    Let $x=T_\omega(q_i)$ and $y\in K_\omega$, then the geodesic distance $d(x,y)=x_i-y_i$.
\end{proposition}

Therefore, we derive the geodesic distances between a corner and a vertex in $K$ and between two points within level-\(n\) cell:

\begin{lemma}\label{lem:corner}
For \(x\in K\) with an address \(x=\pi(\omega)\) and \(i\in I\), the geodesic distance from \(q_i\) to \(x\)
is \begin{equation}\label{eq:corner}
d(q_i,x)=1 - \sum_{n=1}^{\infty} 2^{-n}\mathbf{1}_{\{\omega_n = i\}}=1-x_i.
\end{equation}
\end{lemma}
\begin{proof}
    The lemma follows immediately by taking $\omega=\varnothing$ in Proposition \ref{2.4}.
\end{proof}

\begin{lemma}\label{lem:cell}
For every finite word \(w\) and \(u,v\in K\),
\begin{equation}\label{eq:cell}
 d(T_wu,T_wv)=2^{-|w|}d(u,v).
\end{equation}
\end{lemma}
\begin{proof}
    Each \(T_i\) is a contractive similarity scaling down by a factor of \(1/2\), i.e.
    \[
    d(T_i u,T_i v)=\tfrac12 d(u,v)\qquad(u,v\in K).
    \]
    So their composition \(T_w\) scales distances by \(2^{-|w|}\).
\end{proof}

\begin{lemma}\label{lem:ncell}
Any two points of a level-\(n\) cell can be joined within that cell by a curve of length at most \(2^{1-n}\).
\end{lemma}
\begin{proof}

According to Lemmas ~\ref{lem:corner} and ~\ref{lem:cell}, any point in \(K_\omega\) can be connected to a specified cell corner by a curve of length at most $2^{-|\omega|}$. Two points can then be be connected through this corner by a curve of length at most $2^{1-|\omega|}$.
\end{proof}

From the above, we can know that the geodesic distance $d$ is a metric with the bound \(|x-y|\le d(x,y)\le2\). 

It induces the Euclidean subspace topology. Also, \((K,d)\) is compact. The triangle inequality $|d(x,y)-d(x',y)|\le d(x,x')$ gives
\begin{equation}\label{eq:Flip}
 |F(x)-F(x')|\le d(x,x').
\end{equation}
Consequently \(F\) is continuous and attains its minimum.

Next, we obtain the geodesic distance formula between distinct cells.
\begin{lemma}\label{lem:routes}
If \(\{i,j,k\}=I\) and \(u,v\in K\), then
\begin{equation}\label{eq:routes}
 d(T_iu,T_jv)= \min\left\{ 1-\frac{u_j+v_i}{2},\,
  \frac32-\frac{u_k+v_k}{2}
 \right\}.
\end{equation}
\end{lemma}
\begin{proof}
Referred to Lemma~2.9, Definition~2.10, and the proof of Theorem~2.11 of \cite{Davis2021}, the geodesic has two possible routes: one path visiting \(p_{ij}\) with length
\[ d(T_iu,p_{ij})+d(p_{ij},T_jv),\]
while another path avoiding \(p_{ij}\) must leave \(K_i\) through \(p_{ik}\)
and subsequently enter \(K_j\) through \(p_{jk}\) with length
\[ d(T_iu,p_{ik})+\frac12+d(p_{jk},T_jv).\]
Lemmas~\ref{lem:corner} and \ref{lem:cell} therefore give the two expressions in \eqref{eq:routes}.
\end{proof}

\section{Self-similar identity for the average geodesic distance} \label{sec:auxiliary}
In this section, we introduce an auxiliary function $h$ to derive a self-similar relation for the average geodesic distance $F$, and determine its values at the corners and the six points in $\Sset$.

Let $\Omega$ have distribution $\nu$ and set $Y=\pi(\Omega)$.
Write $\E$ and $\PP$ for expectation and probability. Permuting the
symbols of $\Omega$ shows that $\mu$ is invariant under permutations
of barycentric coordinates. In particular,
\begin{equation}\label{eq:mean-coordinate}
 \E Y_i=\sum_{n\ge1}2^{-n}\PP(\Omega_n=i)=\frac13
 \qquad(i\in I).
\end{equation}
For $r\in\R$, write the positive-part function $r_+=\max\{r,0\}$. For fixed distinct $j,k\in I$, let
\begin{equation}\label{eq:hdef}
 Z=Y_j-Y_k,\qquad h(t)=\E(Z-1+t)_+\quad(0\le t\le1).
\end{equation}
The coordinate symmetry guarantees that the distribution of $Z$ is symmetric about zero and independent of the choice of the ordered pair $(j,k)$. Considering the three possible values of the first symbol $\Omega_1$, we have
\begin{align*}
Z &= \sum_{n\ge 1} 2^{-n}\bigl(\mathbf{1}_{\{\Omega_n=j\}}-\mathbf{1}_{\{\Omega_n=k\}}\bigr) \\
  &= \frac{1}{3}\sum_{\varepsilon\in\{-1,0,1\}}
     \left(\sum_{n\ge 2} 2^{-n}\bigl(\mathbf{1}_{\{\Omega_n=j\}}-\mathbf{1}_{\{\Omega_n=k\}}\bigr)+\varepsilon\right).
\end{align*}
Therefore,
\begin{equation}\label{eq:Zlaw}
 Z\overset{\mathrm d}=\frac{Z'+\varepsilon}{2},\qquad
 \PP(\varepsilon=-1)=\PP(\varepsilon=0)=\PP(\varepsilon=1)=\frac13,
\end{equation}
where $Z'$ has the same distribution as $Z$ and is independent of $\varepsilon$.

\begin{lemma}\label{lem:h}
The function $h$ is non-decreasing, convex, and $1/2$-Lipschitz on $[0,1]$.
Moreover,
\begin{gather}
 h(0)=0,\qquad h(1)=\frac15,\qquad
 0\le h(t)\le\frac t5\quad(0\le t\le1),\label{eq:hbound}\\
 6h(t)=\begin{cases}
 h(2t),&0\le t\le\frac12,\\
 2t-1+h(2-2t)+h(2t-1),&\frac12\le t\le1,
 \end{cases}\label{eq:hrec}
\end{gather}
and $h(t)>0$ for $0<t\le1$.
\end{lemma}
\begin{proof}
The positive-part function \( (Z-1+t)_+\) is convex and non-decreasing in \(t\), and integration preserves both properties, so monotonicity and convexity of $h$ follow. Since $Z\in[-1,1]$, $h(0)=0$.
Equation~\eqref{eq:Zlaw} implies
\[
 \E|Z|=\frac16\E\bigl(|Z+1|+|Z|+|Z-1|\bigr)
       =\frac13+\frac16\E|Z|.
\]
Thus $\E|Z|=2/5$, and by symmetry $h(1)=\E Z_+=1/5$.
Since $h$ is convex, $h(t)\le(1-t)h(0)+th(1)=t/5$.
For $0\le s<t\le1$,
\[
 0\le(Z-1+t)_+-(Z-1+s)_+
 \le(t-s)\one_{\{Z>1-t\}}.
\]
Since $\PP(Z>1-t)\le\PP(Z>0)=1/2$, integration of the above inequality proves that $h$ $1/2$-Lipschitz, i.e.
\begin{equation}\label{eq:hlip}
 |h(t)-h(s)|\le\tfrac12|t-s|\qquad(s,t\in[0,1]).
\end{equation}

From \eqref{eq:Zlaw}, we also know
\begin{equation}\label{eq:h-expanded}
 6h(t)=\E(Z-1+2t)_++\E(Z-2+2t)_++\E(Z-3+2t)_+.
\end{equation}
For $0\le t\le1/2$, the last two terms vanish and the first is $h(2t)$, which proves the first equation in \eqref{eq:hrec}.
For $1/2\le t\le1$, the last term vanishes while the second term equals $h(2t-1)$.
Let \(r=2t-1\ge 0\). By the symmetry of \(Z\) (which gives \(\mathbb{E}Z=0\) and \(\mathbb{E}f(Z)=\mathbb{E}f(-Z)\)) and the identity \(a_+-(-a)_+=a\), we obtain
\[
\mathbb{E}(Z+r)_+=\mathbb{E}(Z+r)+\mathbb{E}(-Z-r)_+=r+\mathbb{E}(Z-r)_+=r+h(1-r).
\]
Substituting this into the first term on the right-hand side of \eqref{eq:h-expanded},
we obtain the second equation in \eqref{eq:hrec}, whose two branches agree at $t=1/2$.

Finally, for $0<t\le1$, choose $m\ge1$ such that $2^{1-m}<t$.
On the event $\Omega_1=\cdots=\Omega_m=j$, which has probability \(3^{-m}\),
\[
 Y_j\ge1-2^{-m},\qquad Y_k\le2^{-m},\qquad
 Z\ge1-2^{1-m}.
\]
Thus,
$h(t)\ge3^{-m}(t-2^{1-m})>0$.
\end{proof}

Now we can give the self-similar identity for the average geodesic distance $F$.
\begin{proposition}\label{prop:recursion}
For $u\in K$ and $\{i,j,k\}=I$,
\begin{equation}\label{eq:Frec}
 F(T_iu)=\frac16\bigl(F(u)+\tfrac73+u_i-h(|u_j-u_k|)\bigr).
\end{equation}
Consequently, the function
\begin{equation}\label{eq:Gdef}
 G=F-\frac7{15}
\end{equation}
satisfies
\begin{equation}\label{eq:Grec}
 6G(T_iu)=G(u)+u_i-h(|u_j-u_k|).
\end{equation}
\end{proposition}
\begin{proof}
Considering the three possibilities of first symbol, we have
\begin{equation}
\begin{aligned}\label{eq:F}
    F(T_iu)&=\int_Kd(T_iu,y)\,d\mu(y) \\
&=\frac{1}{3}\int_Kd(T_iu,T_iv)\,d\mu(v)+\frac{1}{3}\int_Kd(T_iu,T_jv)\,d\mu(v)+\frac{1}{3}\int_Kd(T_iu,T_kv)\,d\mu(v) \\
\end{aligned}
\end{equation}
By \eqref{eq:cell}, the first term in \eqref{eq:F} is $F(u)/6$. By equation~\eqref{eq:routes}, let the lengths of two paths in the second term be
\[
 A=1-\frac{u_j+v_i}{2},\qquad
 B=\frac32-\frac{u_k+v_k}{2}.
\]
Since
\[
 \min\{A,B\}=A-(A-B)_+,
 \qquad
 A-B=\frac12\bigl(v_k-v_i-1+u_k-u_j\bigr).
\]
Combined with \eqref{eq:mean-coordinate}, we have
\[
 \int_Kd(T_iu,T_jv)\,d\mu(v)
 =\frac56-\frac{u_j}{2}-\frac12h((u_k-u_j)_+).
\]
If $u_k\le u_j$, the positive-part correction
vanishes, which can be expressed exactly by $h(0)=0$. The third term \(
 \int_Kd(T_iu,T_kv)\,d\mu(v)
\) in \eqref{eq:F} can be obtained directly from the second by interchanging the roles of \(j\) and \(k\). Consequently,
\begin{align*}
 F(T_iu)
 &=\frac{F(u)}6+\frac59-\frac{u_j+u_k}{6}
   -\frac{h(|u_j-u_k|)}6\\
 &=\frac16\bigl(F(u)+\tfrac73+u_i-h(|u_j-u_k|)\bigr).
\end{align*}
This proves \eqref{eq:Frec}. Substituting \eqref{eq:Gdef} into this relation immediately gives \eqref{eq:Grec}.
\end{proof}

Finally, we consider the distance at the corners and the six points around the central triangular hole.
\begin{lemma}\label{lem:six}
For every $i\in I$, $F(q_i)=2/3$ and $G(q_i)=1/5$.
Moreover, $G(x)=0$ for every $x\in\Sset$.
\end{lemma}
\begin{proof}
By equations ~\eqref{eq:corner} and \eqref{eq:mean-coordinate}, we get
$F(q_i)=\E(1-Y_i)=2/3$. For $\{i,j,k\}=I$, 
Taking \(u=q_j\) in \eqref{eq:Grec}, we obtain
\[
 G(p_{ij})=G(T_iq_j)=\frac16\bigl(\frac15+0-h(1)\bigr)=0.
\]
Then, take \(u=p_{jk}\) in \eqref{eq:Grec}, where \(u_i=0\), \(u_j=u_k=1/2\), and \(G(u)=0\). Thus,
\[
G(s_i)=G(T_ip_{jk})=\frac16\bigl(G(p_{jk})+0-h(0)\bigr)=0.
\]
\end{proof}
We now prove that the average geodesic distance of each point in $\Sset$ is $\frac{7}{15}$. To prove Theorem \ref{thm:main}, we only need to prove that $G(x)>0$ holds for the other points.

\section{Lower bound estimation and its equality condition}\label{sec:bound}

Define $L:\Delta\to[0,\infty)$ by
\begin{equation}\label{eq:Ldef}
 L(u)=\max\{0,\ h(|u_1-u_2|)-u_0,\
 h(|u_0-u_2|)-u_1,\ h(|u_0-u_1|)-u_2\}.
\end{equation}
This function is continuous, non-negative and invariant under coordinate permutations.

Indeed, $L$ can be simplified if the coordinates of $u$ are ordered.
\begin{lemma}\label{lem:order}
If the coordinates of $u\in\Delta$, in decreasing order, are
$\alpha\ge\beta\ge\gamma$, then
\begin{equation}\label{eq:Lsort}
 L(u)=\bigl(h(\alpha-\beta)-\gamma\bigr)_+.
\end{equation}
\end{lemma}
\begin{proof}
By \eqref{eq:hbound},
\[
 h(\beta-\gamma)-\alpha\le\frac{\beta-\gamma}{5}-\alpha
 \le-\frac45\alpha<0.
\]
The Lipschitz estimate \eqref{eq:hlip} gives
\[
 [h(\alpha-\gamma)-\beta]-[h(\alpha-\beta)-\gamma]
 \le\frac{\beta-\gamma}{2}-(\beta-\gamma)\le0.
\]
So $L(u)=\max\{0,h(\alpha-\beta)-\gamma\}$.
\end{proof}

Below we derive a comparison inequality between $L(T_iu)$ and $L(u)$.
\begin{lemma}\label{lem:inequality}
For every $u\in\Delta$ and $\{i,j,k\}=I$,
\begin{equation}\label{eq:inequality}
 6L(T_iu)\le L(u)+u_i-h(|u_j-u_k|).
\end{equation}
If $L(T_iu)>0$, the equality holds in \eqref{eq:inequality} if and only if $u=q_i$.
\end{lemma}
\begin{proof}
By symmetry, take $i=0$ and $u=(a,b,c)$ with $b\ge c$.
Since $a+b+c=1$, the coordinates of $T_0u$ is $(\frac{1+a}{2},\frac b2,\frac c2)$ satisfying
\[
 \frac{1+a}{2}\ge\frac b2\ge\frac c2.
\]
therefore by Lemma~\ref{lem:order},
\[
 6L(T_0u)=\max\{0,W\},\qquad W=6h(a+c/2)-3c.
\]
Set $R=L(u)+a-h(b-c)$. The definition of $L$ implies $R\ge0$,
so it remains to prove $W\le R$.

There are three cases in total to consider.

\smallskip\noindent
\emph{(i) $a\le c\le b$.}
Since $2a+c\le1$, combined with \eqref{eq:hbound} \eqref{eq:hrec}, we have
\[
 W=h(2a+c)-3c\le\frac{2a+c}{5}-3c
   =\frac{2a-14c}{5}\le0.
\]
Thus $L(T_0u)=0$ and \eqref{eq:inequality} holds.

\smallskip\noindent
\emph{(ii) $c\le a\le b$.}
Again $W=h(2a+c)-3c$. By \eqref{eq:Ldef} and \eqref{eq:hlip},
\[
 R\ge a-c+h(b-a)-h(b-c)\ge\frac{a-c}{2}.
\]
Together with \eqref{eq:hbound}, we get
\begin{equation}\label{eq:middle-gap}
 R-W\ge\frac{a-c}{2}-\frac{2a+c}{5}+3c
       =\frac a{10}+\frac{23c}{10}\ge0.
\end{equation}
If $L(T_0u)>0$, then $(a,c)\ne(0,0)$, since $a=c=0$ gives $W=0$.
Hence \eqref{eq:inequality} is strict in this case.

\smallskip\noindent
\emph{(iii) $c\le b\le a$.}
Now $a+c/2\ge1/2$, so by \eqref{eq:hrec},
\[
 W=a-b+h(2b+c)+h(a-b)-3c.
\]
All arguments of $h$ lie in $[0,1]$, since $2b+c\le1$.
Using $L(u)\ge h(a-b)-c$ and \eqref{eq:hbound}, we obtain
\begin{align}
 R-W&\ge b+2c-h(b-c)-h(2b+c)\notag\\
    &\ge b+2c-\frac{b-c}{5}-\frac{2b+c}{5}
      =\frac{2b}{5}+2c.\label{eq:largest-gap}
\end{align}
The last expression is positive unless $b=c=0$. If $b=c=0$, then $u=q_0$, and hence
\[
 T_0u=q_0,\qquad L(q_0)=\frac15,\qquad R=W=\frac65.
\]

The three cases cover all of $\Delta$, and their estimates remain valid on the common boundaries. Together, they establish the inequality and the equality condition stated above.
\end{proof}

By introducing the function $L$, we now give the lower bound of $G$. 
\begin{proposition}\label{prop:bound}
For every $x\in K$,
\begin{equation}\label{eq:global}
 G(x)\ge L(x)\ge0.
\end{equation}
Moreover,
\begin{equation}\label{eq:contact}
 \{x\in K:G(x)=L(x)>0\}=\{q_0,q_1,q_2\}.
\end{equation}
\end{proposition}
\begin{proof}
Let $D=G-L$ on $K$. By subtracting \eqref{eq:inequality} from \eqref{eq:Grec}, we get
\[
 D(T_iu)\ge\frac16D(u)\qquad(u\in K,\ i\in I).
\]
Since $D$ is continuous on the compact set $K$, let $D$ attains its minimum $\delta$ on $K$ at point $x$.
Choose $i\in I$ and $u\in K$ such that $x=T_iu$. Then
\[
 \delta=D(T_iu)\ge\frac16D(u)\ge\frac\delta6,
\]
so $\delta\ge0$.

If $G(x)=L(x)>0$, still write $x=T_iu$ with $u\in K$ and
$\{i,j,k\}=I$. Then \eqref{eq:Grec},
\eqref{eq:global}, and \eqref{eq:inequality} imply that
\[
 G(x)=\frac{G(u)+u_i-h(|u_j-u_k|)}6
 \ge\frac{L(u)+u_i-h(|u_j-u_k|)}6\ge L(x).
\]
If the equality holds throughout, as $L(T_iu)>0$,
Lemma~\ref{lem:inequality} forces $u=q_i$, so $x=q_i$.
Conversely, $G(q_i)=L(q_i)=1/5$ holds immediately for every $i\in I$ according to Lemma~\ref{lem:six} and \eqref{eq:Ldef}.
\end{proof}

Finally, we provide the proof of Theorem~\ref{thm:main}, which determines the median set of $K$.
\begin{proof}[Proof of Theorem~\ref{thm:main}]
From Lemma~\ref{lem:six} and proposition~\ref{prop:bound}, we know that the six points in $\Sset$ must be medians with their minimum average geodesic distance $7/15$, i.e.
\[
 \min_KF=\frac7{15},\qquad \Sset\subseteq\M=\{x\in K:G(x)=0\}.
\]
So we only need to prove that all points attaining minimum average geodesic distance must be in $\Sset$, i.e. $\M\subseteq\Sset$.

Since $\M$ is nonempty and compact, and the barycentric coordinates are continuous, the number
\[
 \rho=\max_{x\in\M}\max_{r\in I}x_r
\]
is well-defined. Also, $\rho\ge1/2$ since $p_{ij}\in \M$.

Let $x\in\M$. Choose $i\in I$ and $u\in K$ such that $x=T_iu$,
and let $\{i,j,k\}=I$. So $G(x)=G(T_iu)=0$. From~\eqref{eq:Grec}, \eqref{eq:global} and \eqref{eq:Ldef}, we have
\begin{equation}\label{eq:zero-chain}
 G(u)=h(|u_j-u_k|)-u_i\le L(u)\le G(u).
\end{equation}
Thus $G(u)=L(u)=h(|u_j-u_k|)-u_i\ge0$.

If this common value is positive, \eqref{eq:contact} implies that
$u\in\{q_0,q_1,q_2\}$. The choice $u=q_i$ would make
$h(|u_j-u_k|)-u_i=-1$, so $u=q_j$ or $u=q_k$.
Consequently, $x=p_{ij}$ or $x=p_{ik}$ and $\max_rx_r=1/2$.

Otherwise, if the common value in \eqref{eq:zero-chain} is zero, then
\begin{equation}\label{eq:zero-tail}
 u\in\M,\qquad u_i=h(|u_j-u_k|).
\end{equation}
Write $a=u_i$ and denote the other coordinates by $b\ge c$.
Since $u\in\M$, $b\le\rho$, we have
\[
 b-c=2b+a-1\le2\rho+a-1,
 \qquad
 a=h(b-c)\le\frac{b-c}{5}\le\frac{2\rho+a-1}{5},
\]
which gives $a\le(2\rho-1)/4$. The largest coordinate of $x=T_iu$
is $x_i=(1+a)/2$, and therefore
\begin{equation}\label{eq:rho}
 \max_rx_r\le\frac12+\frac{2\rho-1}{8}.
\end{equation}
The same bound also holds in the first case of \eqref{eq:zero-chain}, because $\max_rx_r=1/2$ and $\rho\ge1/2$. Taking the maximum in
\eqref{eq:rho} over $x\in\M$, it turns that
\[
 \rho\le\frac12+\frac{2\rho-1}{8},
\]
i.e. \(\rho\le\frac12\). Combined with \(\rho\ge\frac12\), we have \(\rho=\frac12\).
Return to an arbitrary $x=T_iu\in\M$. The positive case in
\eqref{eq:zero-chain} gives a point $p_{ij}$ or $p_{ik}$.
In the zero case,
\[
 \frac{1+u_i}{2}=x_i\le\rho=\frac12,
\]
so $u_i=h(|u_j-u_k|)=0$ by \eqref{eq:zero-tail}, and furthermore, $u_j=u_k$ by Lemma~\ref{lem:h}. Since $u_j+u_k=1$,
$u=p_{jk}$ and $x=s_i$. Thus $\M\subseteq\Sset$.
\end{proof}

\section{Conclusion} 
The main result of this work is to clarify the structure of the median set of Sierpiński gasket. The six-point set formed by three vertices and three side midpoints of the central triangular hole is not merely a candidate median set, but the unique median set, and it minimizes the average geodesic distance with value $7/15$.  

The technique in this paper is also useful for further studies of distance properties and median-type problems on self-similar fractals, where the barycentric coordinates and its associated expectation function are introduced and combined with self-similarity to estimate a global lower bound of the geodesic distance and consider all the medians.

The study on median is significant in the choice of location. The median points are ideal places for the most welcomed and convenient facilities. Moreover, the median serves as a distribution-free and robust estimator of the network’s ``centre'' and median-based node removal is highly destructive in both synthetic and real-world networks, which further reveals the structural criticality of median vertices.

\section{Acknowledgements}
This work is supported by the National Natural Science Foundation of China (Nos. 11871090 and 12271018) and the Shandong Provincial Natural Science Foundation, China (No. ZR202209010046).

\section{Use of generative AI}
During the preparation of this manuscript, the authors used ChatGPT (OpenAI) to assist with language revision. Responsibility for the mathematical arguments, citations, and final text rests with the authors.

\end{sloppypar}
\end{document}